\documentclass{amsart}
\usepackage{mathrsfs}
\usepackage{amssymb,latexsym,amsmath,amsthm,enumitem,mathrsfs}
\usepackage[margin=1in]{geometry}
\usepackage{color}
\usepackage{stmaryrd}
\usepackage{lineno}
\usepackage{bbm}   
\usepackage{scalerel,stackengine}
\usepackage{ esint }% See geometry.pdf to learn the layout options. There are lots.
\usepackage{graphicx}
\usepackage{amssymb}

\newcommand{\R}{\mathbb R}

\newcommand{\Z}{\mathbb Z}
\newcommand{\C}{\mathbb C}
\newcommand{\N}{\mathbb N}
\newcommand{\T}{\mathbb T}

\newcommand{\e}{\varepsilon}

\renewcommand{\a}{\alpha}

\renewcommand{\d}{\delta}

\renewcommand{\j}[1]{\langle #1 \rangle}

\newcommand{\mc}{\mathcal}

\def\set4{\mathcal I}
\def\tup14{(1,2,3,4)}

\def\eps{\varepsilon}
\def\one{{\mathbf 1}}

\newcommand\vwidehat[1]{\arraycolsep=0pt\relax%
\begin{array}{c}
\stretchto{
  \scaleto{
    \scalerel*[\widthof{\ensuremath{#1}}]{\kern-.5pt\bigwedge\kern-.5pt}
    {\rule[-\textheight/2]{1ex}{\textheight}} %WIDTH-LIMITED BIG WEDGE
  }{\textheight} % 
}{0.5ex}\\           % THIS SQUEEZES THE WEDGE TO 0.5ex HEIGHT
#1\\                 % THIS STACKS THE WEDGE ATOP THE ARGUMENT
\rule{-1ex}{0ex}
\end{array}
}
\newtheorem*{comm*}{Comment}

\newtheorem*{lemma*}{Lemma}
\newtheorem*{theorem*}{Theorem}

\newtheorem*{cor*}{Corollary}
\newtheorem{theorem}{Theorem}
\newtheorem{thm}{Theorem}[section]
\newtheorem{conj}[thm]{Conjecture}

\newtheorem{proposition}[thm]{Proposition}
\newtheorem*{proposition*}{Proposition}

\newtheorem{lemma}[thm]{Lemma}
\providecommand{\lessapprox}{\lesssim}

\newsavebox{\openingmathbox}

\usepackage{ bbold }
\stackMath
\newcommand\widecheck[1]{%
\savestack{\tmpbox}{\stretchto{%
  \scaleto{%
    \scalerel*[\widthof{\ensuremath{#1}}]{\kern-.6pt\bigwedge\kern-.6pt}%
    {\rule[-\textheight/2]{1ex}{\textheight}}%WIDTH-LIMITED BIG WEDGE
  }{\textheight}% 
}{0.5ex}}%
\stackon[1pt]{#1}{\scalebox{-1}{\tmpbox}}%
}
\usepackage{ esint }

\begin{document}

\author{Dominique Maldague}
\address{Department of Mathematics\\
UCLA}
\email{dominiquemaldague@gmail.com}

%\keywords{decoupling inequalities, Fourier restriction, square function estimate}
%\subjclass[2020]{42B15, 42B20}

\date{}

\title[Cubic Weyl sums with general coefficients]
{Sharp $L^9$ and high-amplitude $L^8$ estimates for
two-dimensional cubic Weyl sums with general coefficients}

%\tableofcontents

\begin{abstract}
We develop a Fourier restriction approach to cubic Weyl sums that
exploits arithmetic features of the frequencies beyond their
curvature. We prove sharp ninth-moment estimates for arbitrary
complex coefficients, with mixed $\ell^2$--$\ell^\infty$ control,
and sharp eighth-moment estimates on the high-amplitude set,
with coefficients measured in $\ell^4$. The estimates are sharp
in the summation length $N$, up to $C_\e N^\e$ factors.

The proof connects the circle method with the high-low approach
to Fourier decoupling, bringing Wooley's lifting argument into
a Fourier restriction framework. This connection allows us to
handle general coefficients at the odd exponent nine, where the
usual even-moment comparison with the unweighted sum is unavailable. The high-low framework also identifies a concrete estimate that would imply the full eighth-moment bound for bounded coefficients. Partial verification of this estimate yields the high-amplitude eighth-moment result.
\end{abstract}

\maketitle

\section{Introduction}

We study cubic Weyl sums with general coefficients $b_n\in\C$
\[
  F[b](x_1,x_3)=\sum_{N\le n<2N}b_ne(x_1n+x_3n^3).
\]
Here $N\ge2$ is an integer, $e(t)=e^{2\pi it}$, and
$(x_1,x_3)\in\T^2$, with $\T=\R/\Z$.
Weyl sums are a fundamental object in analytic number theory.
The curve $(n,n^3)$ also appears in the Fourier analysis of the periodic
KdV equation; see Bourgain~\cite{front:Bourgain1993}.
For background on mean values of odd cubic Weyl sums, see
Wooley~\cite{front:Wooley2015}.

\subsection{Moment conjectures and previous results\label{conjsec}}

For the special case $b\equiv1$, write $F[1]=F$. The conjectured
moment estimates for $F$ are
\[
    \int_{\T^2}|F|^p
    \le C_p\bigl(N^{p/2}+N^{p-4}\bigr),
    \qquad 2\le p<\infty;
\]
see Wooley~\cite{Odd}. The two powers of $N$ come from different
examples. Exact $L^2$ orthogonality and H\"older's inequality give
the lower bound $N^{p/2}$. The observation that $|F|$ has size
about $N$ in a $c/N$ by $c/N^3$ neighborhood of the origin,
for a sufficiently small constant $c>0$, gives the lower bound
$N^{p-4}$. Although the conjecture allows only a $p$ dependent
constant, it would already be significant to obtain the
conjectured dependence on $N$ up to a $C_{\varepsilon,p}N^\varepsilon$
factor.

For general coefficients, we study inequalities of the form
\[
    \int_{\T^2}|F[b]|^p
    \le C(p,q,N)\|b\|_q^p,
\]
where $\|b\|_q=\left(\sum_{N\le n<2N}|b_n|^q\right)^{1/q}$ for finite $q$, with the usual definition when $q=\infty$.
We refer to these as $(\ell^q,L^p)$ estimates. For $2\le q\le\infty$, we predict that the optimal dependence
of $C(p,q,N)$ on $N$ is determined by the all $1$ coefficients, so we conjecture that
$C(p,q,N)\lesssim_{p,q}(N^{p/2}+N^{p-4})N^{-p/q}$. The $q=2$ case is the discrete restriction conjecture formulated
in Hughes and Wooley~\cite{front:HughesWooley2022}. The $p=8$, $q=4$ conjecture is
\[
    \int_{\T^2}|F[b]|^8\le CN^2\|b\|_4^8.
\]
Our Theorem~\ref{thm:highset} verifies this estimate, up to a
$C_\varepsilon N^\varepsilon$ factor, on the portion of $\T^2$
where $|F[b]|$ achieves sufficiently large values.

For general coefficients measured in $\ell^2$, Bourgain
established the sixth moment estimate~\cite{front:Bourgain1993},
which gives the conjectured bounds for $2\le p\le6$ up to
$C_{\varepsilon,p}N^\varepsilon$ factors. Hu and
Li~\cite{front:HuLi2013} proved the conjectured bounds for
$p\ge14$ using level set estimates for cubic Weyl sums.
Lai and Ding~\cite{front:LaiDing2018} subsequently obtained
the range $p\ge12$ using moment curve decoupling.
Hughes and Wooley~\cite{front:HughesWooley2022} proved the
sharp tenth moment estimate
\[
    \int_{\T^2}|F[b]|^{10}
    \lesssim_\varepsilon N^{1+\varepsilon}\|b\|_2^{10}.
\]
These results allow arbitrarily small power losses; Hughes
and Wooley also remove the loss for $p>10$. Recent work of
Lai and Wu~\cite{front:LaiWu2026} gives a power improvement
over the general-coefficient eighth moment bound obtained
by interpolating between the sixth and tenth moments.

For the all $1$ coefficients, Wooley~\cite{Odd} proved the
sharp ninth moment estimate
\[
    \int_{\T^2}|F|^9\lesssim_\varepsilon N^{5+\varepsilon}.
\]
His proof uses the circle method to lift the two-dimensional
problem to three dimensions and then applies the cubic
Vinogradov mean value theorem. This arithmetic lifting
argument is a central ingredient in our approach.

\subsection{Main results}

Our first result gives a ninth moment estimate for arbitrary
complex coefficients, retaining mixed $\ell^2$--$\ell^\infty$
control.

\begin{theorem}[General coefficients]\label{thm:general}
For every $\varepsilon>0$ and arbitrary complex coefficients,
\begin{equation}\label{eq:finalnine}
    \int_{\T^2}|F[b]|^9
    \lesssim_\varepsilon
    N^{9/2+\varepsilon}\|b\|_2\|b\|_\infty^8.
\end{equation}
\end{theorem}

In particular, when $\|b\|_\infty\le1$, this gives
\[
    \int_{\T^2}|F[b]|^9
    \lesssim_\varepsilon N^{5+\varepsilon},
\]
matching Wooley's bound for the all $1$ coefficients.
At even exponents, orthogonality permits termwise
majorization by the unweighted moment. This comparison
is unavailable at $p=9$, so the general-coefficient
estimate requires a different argument.

Our second result gives the conjectured eighth moment bound,
with coefficients measured in $\ell^4$, on the high-amplitude set.

\begin{theorem}[The conjectured $L^8$ bound on the high-amplitude set]
\label{thm:highset}
There is an absolute constant $C>0$ such that, for every
$\varepsilon>0$ and arbitrary complex coefficients,
\begin{equation}\label{eq:l4high}
    \int_{\{|F[b]|\ge C\sqrt N\,\|b\|_4\}}|F[b]|^8
    \lesssim_\varepsilon N^{2+\varepsilon}\|b\|_4^8.
\end{equation}
\end{theorem}

In particular, if $\|b\|_\infty\le1$, the eighth moment above
$CN^{3/4}$ is $O_\varepsilon(N^{4+\varepsilon})$. For the all $1$ coefficients, the corresponding eighth-moment bound
above amplitude $N^{3/4+\eta}$, for any fixed $\eta>0$, already follows from Wooley's major-arc estimate~\cite[Lemma~2.3]{Odd} together with the classical Weyl inequality.
Both theorems are sharp in their powers of $N$, up to
$C_\varepsilon N^\varepsilon$ factors, as shown by taking
$b_n\equiv1$ and considering the contribution near the origin.

\subsection{The approach}

I have been involved in the development of a
different approach to decoupling from that of Bourgain--Demeter and
Bourgain--Demeter--Guth. This high-low approach has led to sharp level
set estimates for small caps in the plane~\cite{front:FGM2023} and
amplitude dependent wave envelope estimates~\cite{front:GM2022}.
The resulting small cap theory also has applications to exponential
sum estimates in the Gauss circle and Dirichlet divisor problems;
see, for example, Wang~\cite{front:Wang2026}.

The proof studies level sets of $F[b]$ by stopping the
associated square functions at the finest scale where
they exceed their diagonal. The explicit nature of the high-low
proof identifies a particular high-frequency estimate where the
arithmetic of the cubic phase can enter. The conjectural estimate
would resolve the bounded-coefficient eighth moment conjecture.
A large horizontal slice energy argument partially confirms it and
gives Theorem~\ref{thm:highset}; a fourth moment estimate obtained by lifting to the cone gives Theorem~\ref{thm:general}.

The usual planar curve decoupling estimates depend on curvature and
apply to phases much more general than the cubic. It is useful to
compare the cubic problem with this larger class. The phase
$\phi(n)=N^{5/2}\sqrt n$ has the same derivative sizes as $n^3$, but
for suitable weighted coefficients its eighth moment exceeds the
conjectured cubic $\ell^2$ bound.
We formulate an eighth-moment conjecture for general phases
and show that its additional factor $N^{1/2}$ is necessary
in \textsection~\ref{sec:general-phase-levels}.
This example is instructive because its peaks lie below
the coefficient-dependent threshold in
Theorem~\ref{thm:highset}.

\textsection~\ref{sec:highlow} sketches the high-low architecture and explains how the two high-frequency estimates give the main theorems. We then give the precise stopping-time construction. The large horizontal slice energy argument is carried out in \textsection~\ref{sec:tiltedslice}, and the cone lifting argument in \textsection~\ref{sec:lift}. We sum the stopping scales for the ninth moment in \textsection~\ref{sec:ninth-moment-summation}. 

\vspace{3mm}
\noindent\textbf{Thanks:} The author is grateful for conversations with Terence Tao, Larry Guth, and Changkeun Oh related to this problem. 

\vspace{3mm}
\noindent\textbf{Grant acknowledgment:}
The author is supported in part by the National Science Foundation
under Award No.~2556201.
\vspace{3mm}

\noindent\textbf{AI assistance:} 
AI was used to improve exposition and formatting and to help simplify technical details. I also asked AI to do better than the ideas
presented in this manuscript, but it did not provide additional insight.

\section{General phases and the square-root example}
\label{sec:general-phase-levels}

The analytic tools of decoupling are not sensitive to the  arithmetic of the frequency sequence $(n,n^3)$. This is important because the conjectures we presented in \textsection~\ref{conjsec} change if $(n,n^3)$ is replaced by $(n,\phi(n))$, even if $\phi(n)$ has roughly the same derivative properties up to third order as $n^3$. 

Here is the general phase version of the cubic problem. Let
$\phi\in C^3([N,2N];\R)$ satisfy
\begin{equation}\label{eq:general-phase-assumptions}
  |\phi^{(j)}(u)|\sim N^{3-j},
  \qquad 0\le j\le3,\quad N\le u\le2N,
\end{equation}
with fixed implicit constants. Set
\[
  F_\phi[b](x,t)
  =\sum_{N\le n<2N}b_ne(xn+t\phi(n)),
  \qquad (x,t)\in[0,1]^2.
\]
We use $[0,1]^2$ instead of $\T^2$ because $\phi(n)$ need not
be an integer. All implicit constants may depend on the fixed
constants in \eqref{eq:general-phase-assumptions}.

\begin{conj}[Eighth moment for general phases]
\label{conj:general-phase-eighth}
Under \eqref{eq:general-phase-assumptions}, for every
$\varepsilon>0$ and arbitrary complex coefficients,
\[
  \int_{[0,1]^2}|F_\phi[b](x,t)|^8\,dx\,dt
  \lesssim_\varepsilon N^{1/2+\varepsilon}\|b\|_2^8.
\]
\end{conj}

In contrast, the cubic eighth-moment conjecture predicts
$N^\varepsilon\|b\|_2^8$. The following example shows that the
additional factor $N^{1/2}$ is necessary for general phases. The example uses the same square-root construction
as Fu--Guth--Maldague~\cite[Lemma~7.3]{FGMDirichlet}, where
a generalized Dirichlet sequence contains a long arithmetic
progression.
\begin{proposition}[The square-root enemy example]
\label{prop:square-root-enemy}
Let $N$ be a perfect square and set
\[
  \phi(u)=N^{5/2}\sqrt u.
\]
There are coefficients with $\|b\|_2\sim\sqrt N$ such that
\[
  \int_{[0,1]^2}|F_\phi[b](x,t)|^8\,dx\,dt
  \gtrsim N^{9/2}
  \sim N^{1/2}\|b\|_2^8.
\]
\end{proposition}

\begin{proof}
The phase satisfies \eqref{eq:general-phase-assumptions}.
Choose
\[
  b_n=
  \begin{cases}
    N^{1/4},&n\text{ is a square},\\
    0,&\text{otherwise},
  \end{cases}
  \qquad N\le n<2N.
\]
There are $\sim\sqrt N$ nonzero coefficients, so
$\|b\|_2\sim\sqrt N$. Moreover,
\[
  F_\phi[b](x,t)
  =N^{1/4}
    \sum_{\sqrt N\le m<\sqrt{2N}}
       e(xm^2+tN^{5/2}m).
\]
Thus the restriction to square frequencies turns the sum
into a quadratic Weyl sum. For a sufficiently small absolute constant $c>0$, the
summands combine constructively on
\[
  \Omega=
  \left\{(x,t)\in[0,1]^2:
    \|x\|_\T\le cN^{-1},\quad
    \|N^{5/2}t\|_\T\le cN^{-1/2}\right\},
\]
where $\|\cdot\|_\T$ denotes distance to the nearest integer.
On this set,
\[
  |F_\phi[b](x,t)|\gtrsim N^{3/4}.
\]
Since $N^{5/2}$ is an integer, $\Omega$, viewed on $\T^2$,
consists of $N^{5/2}$ boxes of dimensions
$2cN^{-1}$ by $2cN^{-3}$. Hence $|\Omega|=4c^2N^{-3/2}$, and therefore
\[  \int_{[0,1]^2}|F_\phi[b]|^8
  \gtrsim (N^{3/4})^8N^{-3/2}=N^{9/2}.  \]
\end{proof}

For the square-root example,
\[
  \|F_\phi[b]\|_\infty\sim N^{3/4},
  \qquad
  \sqrt N\,\|b\|_4\sim N^{7/8}.
\]
Thus, for sufficiently large $N$, the entire obstruction
lies below the threshold in Theorem~\ref{thm:highset}:
\[
  \int_{\{|F_\phi[b]|<C\sqrt N\,\|b\|_4\}}
       |F_\phi[b]|^8
  \gtrsim N^{1/2}\|b\|_2^8,
  \qquad
  \int_{\{|F_\phi[b]|\ge C\sqrt N\,\|b\|_4\}}
       |F_\phi[b]|^8=0.
\]
This example therefore gives no obstruction in the
high-amplitude regime. We expect the analogue of Theorem~\ref{thm:highset} to hold for general phases, which we intend to pursue in follow-up work. 

\section{Overall proof strategy}\label{sec:highlow}

We sketch the high-low argument, keeping track of the dependence on
the coefficients. By homogeneity we may assume that $\|b\|_\infty=1$,
omitting the zero sequence. For $\alpha>0$, write
\[
  \mathcal U_\alpha
  =\{x\in\T^2:\alpha/2\le |F[b](x)|\le\alpha\}.
\]
The high-low algorithm will relate $F[b]$ to the finest scale square
function which exceeds diagonal size. We first describe this reduction
and explain how the estimates for that square function lead to the
main theorems.

We take substantial technical liberties in this sketch.
The notation $U_{\alpha,r}$ below suppresses the additional indices
in the stopping pieces $U_\alpha^k(I,\ell)$ used in the next section,
where $r=r_\ell$ and the contributions from $I$ are combined.
We also suppress local averaging and use $N$ in place of the
parent scale $r_k$. Throughout this section, $\lessapprox$ suppresses
factors of $C_\varepsilon N^\varepsilon$.

\subsection{Stopping above the diagonal}

For a dyadic scale $r$, partition $[N,2N)$ into intervals $J$ of
length $r$, including any endpoint pieces, and set
\[
  g_r[b]=\sum_J|F_J[b]|^2.
\]
At the two extreme scales,
\[
  g_1[b]=\|b\|_2^2,
  \qquad
  g_N[b]=|F[b]|^2.
\]
The diagonal term in $g_r[b]$ is $\|b\|_2^2$, independently of $r$.
At a point where $|F[b]|$ is much larger than $\|b\|_2$,
there is some $r$ for which $g_r[b]$ also becomes much larger than $\|b\|_2^2$.

Fix a sufficiently large constant $H_0$.
For $\alpha\ge C\|b\|_2$, increase $r$ from the singleton scale
and stop the first time
\[
  g_r[b]\ge H_0\|b\|_2^2.
\]
Write $U_{\alpha,r}$ for the points of $\mathcal U_\alpha$ which
stop at scale $r$. 

The failed test at the preceding scale gives useful information.
In this simplified model, Cauchy--Schwarz gives
\[
  \alpha^2
  \lesssim \frac Nr\,g_{r/2}[b]
  \lesssim \frac Nr\,\|b\|_2^2.
\]
Thus large values of $F[b]$ must stop at short scales.

There are two lower bounds for the stopped square function.
It exceeds the stopping threshold, and Cauchy--Schwarz also gives
\[
  g_r[b]\gtrsim \alpha^2\frac rN.
\]
We retain both by putting
\[
  \lambda=\max\left\{H_0\|b\|_2^2,\,
                         c\alpha^2\frac rN\right\}.
\]
The main reduction, supplied by the local (bilinear) square-function estimate
in Proposition~\ref{prop:high-square-function}, is
\begin{align}
  \alpha^4|U_{\alpha,r}|
  &\lessapprox \int_{\{g_r[b]\ge\lambda\}}g_r[b]^2
       \label{eq:overview-reduction}\\
  &\lesssim \lambda^{-2}
       \int_{\T^2}|g_r[b]-\|b\|_2^2|^4. \notag
\end{align}
The second inequality uses the stopping condition:
on this high set, subtracting the diagonal changes the square
function by only a fixed factor.

This is the basic purpose of the stopping time. It replaces a
large value of $F[b]$ by an estimate for the off-diagonal part of
a square function at a scale controlled by $\alpha$.
The conjectural estimate
\[
  \int_{\T^2}|g_r[b]-\|b\|_2^2|^4
  \lessapprox r^2N^2
\]
would then give
\[
  \alpha^8|U_{\alpha,r}|
  \lessapprox \frac{\alpha^4r^2N^2}{\lambda^2}
  \lesssim N^4,
\]
since $\lambda\gtrsim\alpha^2r/N$.
After summing the stopping pieces and amplitudes, this would prove
the eighth-moment conjecture for bounded coefficients.
The precise version is Conjecture~\ref{conj:hi}.
We instead prove two estimates which give the main theorems.

\subsection{Why high amplitudes help}

For the high-amplitude estimate, it is important to retain the
restriction to $\{g_r[b]\ge\lambda\}$ in the first line of
\eqref{eq:overview-reduction}.

To see why, fix the vertical coordinate $x_3$ and consider
the $L^2$ energy of $g_r[b]-\|b\|_2^2$ along the horizontal
slice. By Parseval, this energy is itself a second square
function:
\begin{align*}
  S_r(x_3)
  &:=\int_\T
       |g_r[b](x_1,x_3)-\|b\|_2^2|^2\,dx_1\\
  &=2\sum_{1\le h<r}
      \left|
        \sum_J\sum_{n,n+h\in J}
          b_{n+h}\overline{b_n}\,
          e\bigl(x_3(3hn^2+3h^2n)\bigr)
      \right|^2.
\end{align*}
Here we have discarded the constant phase $e(x_3h^3)$
inside each modulus. The first square function groups the
original frequencies into intervals $J$ of length $r$; the second groups
pairs of frequencies according to their difference $h$.

The diagonal of this second square function is
\[
  D_r
  =2\sum_{1\le h<r}\sum_J\sum_{n,n+h\in J}
       |b_{n+h}|^2|b_n|^2
  \lesssim r\|b\|_4^4.
\]
This is where the $\ell^4$ norm enters the argument.

Suppose that $g_r[b]\ge\lambda$ somewhere on a horizontal
slice. Since $\lambda\ge H_0\|b\|_2^2$ and
$g_r[b]-\|b\|_2^2$ has at most $2r$ horizontal Fourier
frequencies, Cauchy--Schwarz gives
\[
  S_r(x_3)\gtrsim \frac{\lambda^2}{r}.
\]
Consequently, if
\[
  \lambda\ge C_0r\|b\|_4^2,
\]
then $S_r$ is much larger than its own diagonal.
A sufficiently large value of the first square function
therefore forces a second excess above the diagonal.

The advantage is that the off-diagonal part of $S_r$ has
a useful arithmetic factorization. Its nonzero frequencies
have the form
\[
  \bigl((n+h)^3-n^3\bigr)
  -\bigl((m+h)^3-m^3\bigr)
  =3h(n-m)(n+m+h).
\]
The divisor bound controls the number of ways a nonzero
integer can occur in this expression.
In this idealized model, orthogonality and
Cauchy--Schwarz in the coefficients then give
\[
  \int_\T |S_r-D_r|^2\,dx_3
  \lessapprox r\|b\|_4^8.
\]
We can now return to the high part of $g_r[b]$.
Every horizontal slice meeting $\{g_r[b]\ge\lambda\}$ has
$S_r\gtrsim\lambda^2/r$ and, under our height condition,
$S_r-D_r\sim S_r$. Summing the energy on these slices gives
\begin{align}
  \int_{\{g_r[b]\ge\lambda\}}g_r[b]^2
  &\lesssim
    \frac r{\lambda^2}
    \int_\T|S_r-D_r|^2\,dx_3
    \notag\\
  &\lessapprox
    \frac{r^2\|b\|_4^8}{\lambda^2}.
    \label{eq:overview-high-amplitude}
\end{align}
This is the idealized form of
Proposition~\ref{lem:highhigh}.
The restriction to high values is essential here:
it allows us to control the slice energy by its
off-diagonal part.

It remains to translate the height condition
$\lambda\ge C_0r\|b\|_4^2$ into a condition on $F[b]$.
Recall that $\lambda\gtrsim\alpha^2r/N$.
The factor $r$ therefore cancels, and it suffices to have
\[
  \alpha\ge C\sqrt N\,\|b\|_4.
\]
Thus the same amplitude threshold works at every stopping
scale. Combining \eqref{eq:overview-reduction} with
\eqref{eq:overview-high-amplitude} gives
\[
  \alpha^8|U_{\alpha,r}|
  \lessapprox
  \frac{\alpha^4r^2}{\lambda^2}\|b\|_4^8
  \lesssim N^2\|b\|_4^8.
\]
Summing over the stopping scales and dyadic amplitudes
proves Theorem~\ref{thm:highset}.

For the all $1$ coefficients, the amplitude threshold is
$CN^{3/4}$ and the required height is $C_0r\sqrt N$.
Since the stopping condition already gives $\lambda\ge H_0N$,
this height is automatic when $r$ is a sufficiently small
multiple of $\sqrt N$.
%%%%%%

\subsection{Trading a scale loss for an extra moment}

At lower amplitudes, the second excess above the diagonal is no
longer guaranteed. We instead estimate the full fourth moment of
the off-diagonal square function.

The fact that this is an even integer moment is crucial.
On the full torus, we can expand the fourth power, use
orthogonality, and bound each surviving coefficient by $1$.
In our simplified notation, this gives
\[
  \int_{\T^2}|g_r[b]-\|b\|_2^2|^4
  \le
  \int_{\T^2}|g_r[1]-N|^4.
\]
We can therefore remove the coefficients before applying
Wooley's arithmetic lifting method to the resulting unweighted
expression. Proposition~\ref{lem:highgen} obtains
\[
  \int_{\T^2}|g_r[b]-\|b\|_2^2|^4
  \lessapprox r^{5/2}N^2
\]
without a restriction on $r$. This loses a factor of $r^{1/2}$ compared with the conjectured
bound. The high-low argument turns this scale loss into a
different moment estimate for $F[b]$. Indeed, the stopping-scale
estimate above gives
\[
  r^{1/2}\lessapprox \frac{\sqrt N\,\|b\|_2}{\alpha}.
\]
Thus the loss can be exchanged for one additional power of the
amplitude. Although we removed the coefficients from the
arithmetic estimate, their $\ell^2$ norm is still recorded in
the stopping scale.

More precisely, \eqref{eq:overview-reduction} and
$\lambda\gtrsim\alpha^2r/N$ give
\[
  \alpha^8|U_{\alpha,r}|
  \lessapprox
  \frac{\alpha^4r^{5/2}N^2}{\lambda^2}
  \lesssim N^4r^{1/2}.
\]
Using the stopping-scale estimate, we conclude that
\[
  \alpha^9|U_{\alpha,r}|
  \lessapprox N^{9/2}\|b\|_2.
\]
This is how a fourth-moment arithmetic estimate produces a
ninth-moment bound for general coefficients. The arithmetic
input remains at an even integer exponent, where the
comparison with the unweighted sum is available; the scale
loss determines the final exponent for $F[b]$.

The remaining amplitudes are controlled by Parseval.
Summing over the stopping scales and dyadic amplitudes,
and restoring homogeneity, gives
Theorem~\ref{thm:general}.

\section{Set-up for the high-low argument}

By homogeneity we may assume \(\|b\|_\infty=1\), omitting the zero sequence. For \(\alpha>C\), and an absolute constant $C$ we are permitted to choose, write
\[
 \mathcal U_\alpha=\{(x_1,x_3)\in\T^2:\alpha/2\le |F[b](x_1,x_3)|\le\alpha\}.
\]
One may think of $\a$ as lying in the range between $\|b\|_{2}\le \a\le \|b\|_1 $, though we do not use that yet. The key inequality relating $F[b]$ to the stopped square function requires a bilinear inequality, which introduces some standard broad-narrow technicality before we can specify the square function precisely. 

Here is some notation that we will use to carry out the technical set-up. 

\begin{itemize}
  \item Fix a dyadic $0<\delta<1/10$. Assume without loss of generality that $N\in 2^\N$. 

  \item Use increasing dyadic scales
  $r_0=1<\cdots<r_M=N$ defined by
  \[
    r_j=\min\bigl(2^{j\lceil\delta\log_2N\rceil},N\bigr)
  \]
  up to the first occurrence of $N$. Thus $M\le1+\delta^{-1}$
  and
  \[
    \frac{r_k}{r_{k-1}}\le2N^\delta,
    \qquad 1\le k\le M.
  \]

  \item With this indexing the children of a scale-$k$ parent
  have scale index $k-1$. Set
  \[
    A=\max\left(M,2,\max_{1\le k\le M}\frac{r_k}{r_{k-1}}\right),
  \]
  so that $(1+1/A)^M\le e$.
\end{itemize}

\subsection{Selecting a broad parent}\label{sec:twoscale}

For an interval $I\subset[N,2N)$, write $F_I[b]$ to denote
\[
  F_I[b](x_1,x_3):=\sum_{n\in I}b_ne(x_1n+x_3n^3).
\]
The next step in the high-low set-up is to further decompose
$\mathcal U_\alpha$ into
\[
  \mathcal U_\alpha
  =\bigcup_{k,I}U_\alpha^k(I).
\]
On the points of $U_\alpha^k(I)$, $I$ has length about $r_k$ and is the coarsest parent along
a selected chain for which a bilinear (\emph{broad}) expression
within $F[b]$ dominates. 

At scale $r_k$, partition $[N,2N)$ into the intervals
\[
  [N+mr_k,N+(m+1)r_k),
  \qquad 0\le m<N/r_k.
\]
For $k<M$, let $\mathcal I_k$ consist of the unions of two or
three consecutive intervals in this partition, and set
$\mathcal I_M=\{[N,2N)\}$.
For $I\in\mathcal I_k$, $k\ge1$, write $J_1,\dots,J_m$ for its
consecutive subintervals of length $r_{k-1}$, and set
\[
  \mathcal B_I(x)
  =\sum_{\substack{i<j\\j-i\ge2}}
      |F_{J_i}[b](x)F_{J_j}[b](x)|.
\]

\begin{lemma}[Broad--narrow inequality]
\label{cor:minor-BN}
There is a disjoint measurable partition
\[
  \mathcal U_\alpha
  =\bigsqcup_{k=1}^M
     \bigsqcup_{I\in\mathcal I_k}U_\alpha^k(I)
\]
such that, on $U_\alpha^k(I)$,
\begin{equation}\label{eq:parent-broad}
  |F[b](x)|^2
  \lesssim A\frac{r_k}{r_{k-1}}\,\mathcal B_I(x).
\end{equation}
Consequently, for $p\ge2$,
\begin{equation}\label{eq:constant-BN-recurrence}
  \alpha^p|\mathcal U_\alpha|
  \lesssim_p A^{p/2}
  \sum_{k=1}^M\sum_{I\in\mathcal I_k}
  \left(\frac{r_k}{r_{k-1}}\right)^{p/2}
  \int_{U_\alpha^k(I)}\mathcal B_I(x)^{p/2}\,dx.
\end{equation}
\end{lemma}

\begin{proof}
We perform a broad-narrow algorithm at $x\in \mc{U}_\a$. Start with $I=[N,2N)$. At each step, choose a child $J_p$
maximizing $|F_{J_p}[b](x)|$, taking the first in case of a tie.
Let $I'$ be the union of $J_p$ and its immediate neighbors in $I$.

In the \emph{narrow} case,
\[
  |F_I[b](x)|^2\le(1+1/A)|F_{I'}[b](x)|^2,
\]
and we pass to $I'$. Otherwise, stop in the \emph{broad} case.

The accumulated loss from the narrow steps is at most
$(1+1/A)^M\le e$. A terminal parent at scale $r_0=1$ contains
at most three integers. Thus, for $\alpha>C$, every point of
$\mathcal U_\alpha$ stops in the broad case.

At a broad stop, the triangle inequality gives
\[
  \sum_{J_j\not\subset I'}|F_{J_j}[b](x)|
  \gtrsim A^{-1}|F_I[b](x)|.
\]
There are at most $3r_k/r_{k-1}$ children, so maximality also gives
\[
  |F_{J_p}[b](x)|
  \ge \frac{r_{k-1}}{3r_k}|F_I[b](x)|.
\]
Every omitted child is nonadjacent to $J_p$. Multiplying these
two bounds therefore yields
\[
  \mathcal B_I(x)
  \gtrsim A^{-1}\frac{r_{k-1}}{r_k}|F_I[b](x)|^2,
\]
which proves \eqref{eq:parent-broad}. Assigning each point to its
first broad stop gives the partition. The integrated inequality
follows from $|F[b]|\ge\alpha/2$ on $\mathcal U_\alpha$.
\end{proof}

\subsection{Tracking auxiliary square function behavior}
\label{sec:bil}

We keep track of the behavior of various square functions associated
to $F[b]$ and $I$ on $U_\alpha^k(I)$. For $0\le j\le k$, let
$I_j\subset I$ index the intervals in the partition of $I$ induced
by the grid $N+r_j\mathbb Z$, including any endpoint pieces. Set
\[
  g_{I,j}=\sum_{I_j\subset I}|F_{I_j}[b]|^2,
  \qquad
  G_{I,j}=g_{I,j}*W_{I,j},
\]
where $W_{I,j}$ is a weight function we define presently.
All convolutions are on $\T^2$.

Let $w(z)=c_s(1+|z|^2)^{-s}$, with $s=12$ and
$\int_{\R^2}w=1$. Write $a_I$ for the initial point of $I$,
and take $W_{I,j}$ to be the periodization of
\begin{equation}\label{eq:parent-weight}
  Nr_k r_j^2\,
  w\bigl(r_j(x_1+3a_I^2x_3),\,Nr_k r_jx_3\bigr).
\end{equation}
Thus $W_{I,j}$ is nonnegative and has integral one.

The properties of these weights that we will use are:
\begin{itemize}
  \item If $u,v$ belong to one occupied $r_j$-block in $I$, then
  \[
    |u-v|\le r_j,\qquad
    |u^3-v^3-3a_I^2(u-v)|
    =|u-v|\,|u^2+uv+v^2-3a_I^2|
    \lesssim Nr_k r_j.
  \]
  These inequalities describe the Fourier support of $g_{I,j}$.

  \item In the coordinates $(x_1+3a_I^2x_3,x_3)$, the averaging
  rectangle has side lengths $r_j^{-1}$ and $(Nr_k r_j)^{-1}$.

  \item Write
  \[
    T_{I,j}x
    =\bigl(r_j(x_1+3a_I^2x_3),\,Nr_k r_jx_3\bigr).
  \]
  We have
  \begin{equation}\label{eq:kernel-comp}
    g_{I,j}(x)\lesssim G_{I,j}(x)
    \lesssim
    (1+|T_{I,j}(x-z)|)^{2s}G_{I,j}(z),
  \end{equation}
  for lifts of $x,z$ to $\R^2$. In particular, $G_{I,j}$ varies
  by at most a fixed factor on one averaging rectangle.
\end{itemize}

For the last assertion, choose a smooth Fourier cutoff equal to one
on the support described above, and let $\eta_{I,j}$ be the
periodization of its inverse transform. The cutoff can be chosen so
that $|\eta_{I,j}|\lesssim W_{I,j}$. Since $\widehat\eta_{I,j}=1$
on the Fourier support of $g_{I,j}$, Fourier inversion and
$g_{I,j}\ge0$ give
\[
  g_{I,j}=g_{I,j}*\eta_{I,j},
  \qquad
  g_{I,j}\le g_{I,j}*|\eta_{I,j}|
  \lesssim g_{I,j}*W_{I,j}=G_{I,j}.
\]
The second inequality in \eqref{eq:kernel-comp} follows from
\[
  w(y+z)\lesssim(1+|z|)^{2s}w(y)
\]
after periodization.

Expanding the squares, write
\[
  g_{I,j}=D_I+g_{I,j}^{\mathrm{off}},
  \qquad
  D_I:=\sum_{n\in I}|b_n|^2,
\]
where
\[
  g_{I,j}^{\mathrm{off}}(x)
  =
  \sum_{I_j\subset I}
  \sum_{\substack{n,m\in I_j\\n\ne m}}
  b_n\overline{b_m}\,
  e\bigl(x_1(n-m)+x_3(n^3-m^3)\bigr).
\]
Since $W_{I,j}$ has integral one,
\begin{equation}\label{eq:Gr-off-decomposition}
  G_{I,j}
  =D_I+G_{I,j}^{\mathrm{off}},
  \qquad
  G_{I,j}^{\mathrm{off}}
  :=g_{I,j}^{\mathrm{off}}*W_{I,j}.
\end{equation}

\paragraph{The first crossing in the finer scale.}
Choose a fixed large $H_0$ and take $x\in U_\alpha^k(I)$.
The singleton value is
\[
  G_{I,0}=D_I\le\|b\|_2^2.
\]
At the parent scale, at most three grid blocks of length $r_k$
cover $I$. The narrow descent gives
$|F[b](x)|^2\le e|F_I[b](x)|^2$, so Cauchy--Schwarz and
\eqref{eq:kernel-comp} imply
\begin{equation}\label{eq:parent-top}
  \alpha^2
  \le4e|F_I[b](x)|^2
  \le12e\,g_{I,k}(x)
  \lesssim G_{I,k}(x).
\end{equation}
Thus $\alpha\ge C\|b\|_2$, for a sufficiently large absolute
constant $C$, guarantees a crossing on every assigned parent.
Here and below, $H_0$ is fixed before choosing $C$.

Set
\[
  \ell(x)
  =\min\{0\le j\le k:G_{I,j}(x)\ge H_0\|b\|_2^2\},
  \qquad
  U_\alpha^k(I,\ell)
  =\{x\in U_\alpha^k(I):\ell(x)=\ell\}.
\]
Then $1\le\ell\le k$.

\begin{lemma}[Pointwise control on $U_\alpha^k(I,\ell)$]
\label{lem:crossing-control}
For an absolute constant $c>0$, on $U_\alpha^k(I,\ell)$ we have
\begin{equation}\label{eq:parent-overshoot}
  \max\left\{H_0\|b\|_2^2,\,
       c\alpha^2\frac{r_\ell}{r_k}\right\}
  \le G_{I,\ell}
  <
  \left(\frac{r_\ell}{r_{\ell-1}}\right)^3H_0\|b\|_2^2.
\end{equation}
Moreover,
\[
  r_{\ell-1}
  \lesssim \frac{H_0\|b\|_2^2r_k}{\alpha^2}.
\]
\end{lemma}

\begin{proof}
Nesting and \eqref{eq:parent-weight} give
\[
  g_{I,\ell}
  \le\frac{r_\ell}{r_{\ell-1}}g_{I,\ell-1},
  \qquad
  W_{I,\ell}
  \le
  \left(\frac{r_\ell}{r_{\ell-1}}\right)^2W_{I,\ell-1}.
\]
Convolving these inequalities and using the preceding failed test
proves the upper bound in \eqref{eq:parent-overshoot}.

For any $0\le j\le k$, the narrow descent and Cauchy--Schwarz give
\[
  \alpha^2
  \lesssim |F_I[b](x)|^2
  \le \frac{3r_k}{r_j}g_{I,j}(x)
  \lesssim \frac{r_k}{r_j}G_{I,j}(x).
\]
Taking $j=\ell$ gives the second lower bound.
Taking $j=\ell-1$ and using
$G_{I,\ell-1}<H_0\|b\|_2^2$ gives the bound on $r_{\ell-1}$.
\end{proof}

The first crossing uses no monotonicity. We retain the sparse scale
sequence, so its overshoot is the scale-ratio factor in
\eqref{eq:parent-overshoot}.

\subsection{The local bilinear square-function estimate}

First suppose $\ell<k$, so that $r=r_\ell$ divides the length
of a broad child. Fix $I\in\mathcal I_k$ and tile $\T^2$ by small
fixed multiples $Q$ of the averaging rectangles for $I,\ell$.
Thus, in the coordinates $(x_1+3a_I^2x_3,x_3)$, these tiles have
side lengths comparable to $r^{-1}$ and $(Nr_kr)^{-1}$.

\begin{proposition}[Local bilinear square-function estimate]
\label{locbil}
For any such tile $Q$ and any $z_Q\in Q$,
\begin{equation}\label{eq:parent-localbil}
  \sum_{\substack{i<j\\j-i\ge2}}
  \int_Q |F_{J_i}[b]F_{J_j}[b]|^2
  \lesssim
  \left(\frac{r_k}{r_{k-1}}\right)^2
  |Q|\,G_{I,\ell}(z_Q)^2.
\end{equation}
The implicit constant is independent of $N,k,\ell,I$, and $b$.
\end{proposition}

\begin{proof}
We work on a lift of $Q$ to $\R^2$, extend all sums periodically,
and suppress $[b]$. For a Schwartz cutoff with $|\psi_Q|\ge1$
on $Q$, we have
\[
 \sum_{\substack{i<j\\j-i\ge2}}\int_Q|F_{J_i}F_{J_j}|^2
 \le
 \sum_{\substack{i<j\\j-i\ge2}}
    \int_{\R^2}|F_{J_i}F_{J_j}|^2|\psi_Q|^2.
\]
We take $\psi_Q(x)=\psi\bigl(T_{I,\ell}(x-z_Q)\bigr)$,
where $\psi$ is a fixed Schwartz function with compact Fourier
support and $|\psi|\ge1$ on a sufficiently large fixed ball.
Fix one pair $i<j$ with $j-i\ge2$, and partition $J_i,J_j$
into blocks $\tau,\tau'$ of length $r$. Expanding the product
and applying Plancherel gives
\[
 \int_{\R^2}|F_{J_i}F_{J_j}|^2|\psi_Q|^2
 =\int_{\R^2}\left|
     \sum_{\substack{\tau\subset J_i\\\tau'\subset J_j}}
       \widehat{\psi_QF_\tau F_{\tau'}}(\xi)
   \right|^2\,d\xi.
\]
We bound the overlap of the Fourier supports by counting approximate
solutions. The support of $\widehat{\psi_QF_\tau F_{\tau'}}$ is
contained in the frequency set of $F_\tau F_{\tau'}$ enlarged by a
fixed multiple of the rectangle dual to $Q$. Thus, if several such
supports contain a common frequency, their corresponding pairs
$(u,v),(u',v')\in J_i\times J_j$ satisfy
\begin{align*}
 |u+v-u'-v'|&\lesssim r,\\
 |u^3+v^3-u'^3-v'^3-3a_I^2(u+v-u'-v')|
 &\lesssim Nr_kr.
\end{align*}
By the mean value theorem, there are $s\in J_i$ and $t\in J_j$
such that
\begin{align*}
 &u^3+v^3-u'^3-v'^3-3a_I^2(u+v-u'-v')\\
 &\qquad=3(s^2-t^2)(u-u')
          +3(t^2-a_I^2)(u+v-u'-v').
\end{align*}
Since $t-s\ge r_{k-1}$ and $s+t\ge2N$, while
$|t^2-a_I^2|\lesssim Nr_k$, the two approximate relations give
\[
 Nr_{k-1}|u-u'|\lesssim Nr_kr,
 \qquad
 |v-v'|\le |u-u'|+O(r).
\]
Fixing one pair $(u,v)$ therefore places all the others in a rectangle
with side lengths $O((r_k/r_{k-1})r)$. Since the fine blocks have
length $r$, there are at most $O((r_k/r_{k-1})^2)$ possible pairs
$\tau\times\tau'$. This is the required overlap bound.

Cauchy--Schwarz in frequency space and Plancherel now give
\[
 \int_{\R^2}|F_{J_i}F_{J_j}|^2|\psi_Q|^2
 \lesssim\left(\frac{r_k}{r_{k-1}}\right)^2
       \sum_{\substack{\tau\subset J_i\\\tau'\subset J_j}}
          \|\psi_QF_\tau F_{\tau'}\|_{L^2(\R^2)}^2.
\]
In the sum over separated children, each pair of fine blocks occurs
at most once, so
\[
 \sum_{\substack{i<j\\j-i\ge2}}
   \sum_{\substack{\tau\subset J_i\\\tau'\subset J_j}}
      |F_\tau|^2|F_{\tau'}|^2
 \le\left(\sum_{\tau\subset I}|F_\tau|^2\right)^2
 =g_{I,\ell}^2.
\]
It follows that
\[
 \sum_{\substack{i<j\\j-i\ge2}}\int_Q|F_{J_i}F_{J_j}|^2
 \lesssim\left(\frac{r_k}{r_{k-1}}\right)^2
       \int_{\R^2}g_{I,\ell}(x)^2|\psi_Q(x)|^2\,dx.
\]

Finally, \eqref{eq:kernel-comp} and the cutoff bound
$|\psi_Q(x)|\lesssim(1+|T_{I,\ell}(x-z_Q)|)^{-2s-2}$ give
\begin{align*}
 \int_{\R^2}g_{I,\ell}(x)^2|\psi_Q(x)|^2\,dx
 &\lesssim G_{I,\ell}(z_Q)^2
       \int_{\R^2}(1+|T_{I,\ell}(x-z_Q)|)^{-4}\,dx\\
 &\lesssim\frac{G_{I,\ell}(z_Q)^2}{Nr_kr^2}
 \asymp |Q|\,G_{I,\ell}(z_Q)^2,
\end{align*}
since $\det T_{I,\ell}=Nr_kr^2$. Combining the last two bounds
proves \eqref{eq:parent-localbil}.
\end{proof}

\subsection{Summary of reductions from the high-low architecture and a high frequency conjecture}
We collect the reductions we have made in this section in the following proposition. 

\begin{proposition}[Reduction to a high square function]
\label{prop:high-square-function}
Assume $\|b\|_\infty=1$ and $\alpha\ge C\|b\|_2$, with $C$
sufficiently large. The stopping sets constructed above give a
disjoint measurable partition
\[
  \mathcal U_\alpha
  =
  \bigsqcup_{1\le\ell\le k\le M}
  \bigsqcup_{I\in\mathcal I_k}U_\alpha^k(I,\ell).
\]
Fix $k,\ell$, and write
\[
  G=\sum_{I\in\mathcal I_k}G_{I,\ell},
  \qquad
  D_k=\sum_{I\in\mathcal I_k}\sum_{n\in I}|b_n|^2,
  \qquad
  \lambda
  =\max\left\{10\|b\|_2^2,\,
       c\alpha^2\frac{r_\ell}{r_k}\right\},
\]
where $c>0$ is a sufficiently small absolute constant.

For each $I\in\mathcal I_k$, there is a union $V_{I,\ell}$ of
averaging tiles for $I,\ell$ containing $U_\alpha^k(I,\ell)$.
On this union,
\begin{equation}\label{eq:selected-tile-height}
  \lambda\le G_{I,\ell}
  \lesssim
  \left(\frac{r_\ell}{r_{\ell-1}}\right)^3H_0\|b\|_2^2.
\end{equation}
Moreover,
\begin{align}
  \alpha^4\sum_{I\in\mathcal I_k}|U_\alpha^k(I,\ell)|
  &\lesssim
  A^2\left(\frac{r_k}{r_{k-1}}\right)^6
  \sum_{I\in\mathcal I_k}
       \int_{V_{I,\ell}}G_{I,\ell}^2
       \label{eq:selected-parent-reduction}\\
  &\lesssim_\delta
  N^{8\delta}\int_{\{G\ge\lambda\}}G^2.
       \label{eq:tilt-height}
\end{align}

The constant Fourier coefficient of $G$ is $D_k$, and
\[
  D_k\le6\|b\|_2^2.
\]
In particular,
\[
  G-D_k\ge\frac25G
  \qquad\text{on }\{G\ge\lambda\}.
\]
Consequently,
\begin{equation}\label{eq:high-lemma-reduction}
  \boxed{\displaystyle
  \alpha^4\sum_{I\in\mathcal I_k}|U_\alpha^k(I,\ell)|
  \lesssim_\delta
  \frac{N^{8\delta}}{\lambda^2}
  \int_{\T^2}|G-D_k|^4.}
\end{equation}
All these conclusions also hold when $\ell=k$.
\end{proposition}

\begin{proof}
Let $V_{I,\ell}$ be the union of averaging tiles meeting
$U_\alpha^k(I,\ell)$. The pointwise bounds from
Lemma~\ref{lem:crossing-control}, together with local comparability,
give \eqref{eq:selected-tile-height}, after choosing $H_0$ sufficiently
large and $c$ sufficiently small.

For $\ell<k$, fix a tile $Q\subset V_{I,\ell}$.
There are $O((r_k/r_{k-1})^2)$ child pairs, so the broad--narrow
inequality and Cauchy--Schwarz over these pairs give
\begin{align*}
  \alpha^4|U_\alpha^k(I,\ell)\cap Q|
  &\lesssim A^2\left(\frac{r_k}{r_{k-1}}\right)^4
    \sum_{\substack{i<j\\j-i\ge2}}
    \int_Q|F_{J_i}[b]F_{J_j}[b]|^2\\
  &\lesssim A^2\left(\frac{r_k}{r_{k-1}}\right)^6
    \int_QG_{I,\ell}^2.
\end{align*}
The second inequality uses Proposition~\ref{locbil} and local
comparability of $G_{I,\ell}$ on $Q$. Summing over the selected
tiles and parents proves \eqref{eq:selected-parent-reduction}.
When $\ell=k$, \eqref{eq:parent-top} gives
\[
  \alpha^4|U_\alpha^k(I,k)|
  \lesssim\int_{U_\alpha^k(I,k)}G_{I,k}^2
  \le\int_{V_{I,k}}G_{I,k}^2,
\]
so summing over the parents gives the same bound.

Since $G_{I,\ell}\ge\lambda$ on $V_{I,\ell}$, positivity gives
\[
  \sum_I\mathbf 1_{V_{I,\ell}}G_{I,\ell}^2
  \le \mathbf 1_{\{G\ge\lambda\}}G^2.
\]
Together with
$A^2(r_k/r_{k-1})^6\lesssim_\delta N^{8\delta}$, this proves
\eqref{eq:tilt-height}.

Each weight has integral one, and each frequency belongs to at most
six parents, giving the stated formula and bound for $D_k$.
On $\{G\ge\lambda\}$, we therefore have
\[
  G-D_k\ge\frac25G\ge\frac25\lambda,
  \qquad
  G^2\lesssim\lambda^{-2}|G-D_k|^4.
\]
Substitution into \eqref{eq:tilt-height} proves
\eqref{eq:high-lemma-reduction}.
\end{proof}

We have reduced the problem to controlling
\eqref{eq:high-lemma-reduction}, for which we have the following
conjecture.
\begin{conj}\label{conj:hi}
In the set-up from the previous proposition, we have
\[
    \int_{\T^2}|G-D_k|^4
    \lesssim_\e N^\e r_l^2N^2.
\]
\end{conj}
If true, then combined with
Proposition~\ref{prop:high-square-function}, this gives, for each
fixed $k,l$,
\[
    \a^4\sum_I |U_\a^k(I,l)|
    \lesssim_{\e,\d}
    N^{\e+8\d}\frac{r_l^2N^2}{\lambda^2}.
\]
Since $\lambda\gtrsim \a^2r_l/r_k$, it follows that
\[
    \a^8\sum_I |U_\a^k(I,l)|
    \lesssim_{\e,\d}
    N^{\e+8\d}r_k^2N^2
    \le N^{4+\e+8\d}.
\]
Summing over the scales and dyadic amplitudes, and choosing the
power losses sufficiently small, yields the conjectured eighth
moment estimate. The contribution from $|F[b]|\lesssim\sqrt N$
is bounded by $O(N^4)$ using Parseval.

Proposition~\ref{lem:highhigh} gives the required high-set
estimate when $\lambda\ge C_0r_\ell\|b\|_4^2$, yielding
Theorem~\ref{thm:highset}.
Since $\lambda\ge10\|b\|_2^2$, a sufficient scale condition is
\[
  r_\ell\ll\frac{\|b\|_2^2}{\|b\|_4^2}.
\]
For the all $1$ coefficients, this is $r_\ell\ll N^{1/2}$.
Proposition~\ref{lem:highgen} gives a fourth-moment bound
with a loss of $r_\ell^{1/2}$ compared with
Conjecture~\ref{conj:hi}, yielding Theorem~\ref{thm:general}.

\section{Cubic high frequency analysis: large horizontal slice energy}
\label{sec:tiltedslice}

\begin{proposition}\label{lem:highhigh}
In the setting of Proposition~\ref{prop:high-square-function},
suppose that
\[
    \lambda\ge C_0r_l\|b\|_4^2,
\]
where $C_0$ is a sufficiently large absolute constant. Then
\begin{equation}\label{can}
    \int_{\{G\ge\lambda\}}G^2
    \lesssim_\e N^\e
    \frac{r_l^2\|b\|_4^8}{\lambda^2}.
\end{equation}
\end{proposition}

Granting the proposition, we first prove
Theorem~\ref{thm:highset}.

\begin{proof}[Proof of Theorem~\ref{thm:highset}]
Assume without loss of generality that $\|b\|_\infty=1$.
Decomposing into dyadic amplitude ranges gives
\[
    \int_{\{|F[b]|\ge C\sqrt N\,\|b\|_4\}}|F[b]|^8
    \le \sum_\a \a^8|\mc{U}_\a|,
\]
where the sum is over $O(\log N)$ dyadic values
$\a\in[C\sqrt N\,\|b\|_4,2N]$.

Since $\|b\|_2\le N^{1/4}\|b\|_4$, these amplitudes satisfy
$\alpha\ge C\|b\|_2$, as required by
Proposition~\ref{prop:high-square-function}. Apply Proposition~\ref{prop:high-square-function} to decompose
$\mc{U}_\a$ into subsets $U_\a^k(I,l)$, and fix $k,l$.
The height in that proposition satisfies
\[
    \lambda
    \ge c\a^2\frac{r_l}{r_k}
    \ge cC^2N\|b\|_4^2\frac{r_l}{r_k}
    \ge C_0r_l\|b\|_4^2,
\]
provided that $C$ is sufficiently large, since $r_k\le N$.
Thus Proposition~\ref{lem:highhigh} applies. Combining it with
Proposition~\ref{prop:high-square-function}, for any $\eta>0$,
we obtain
\begin{align*}
    \a^8\sum_I|U_\a^k(I,l)|
    &\lesssim_{\eta,\d}
      N^{\eta+8\d}
      \frac{\a^4r_l^2}{\lambda^2}\|b\|_4^8\\
    &\lesssim_{\eta,\d}
      N^{\eta+8\d}r_k^2\|b\|_4^8\\
    &\le N^{2+\eta+8\d}\|b\|_4^8.
\end{align*}
There are $O_\d(1)$ choices of $k,l$. Summing over these choices
and the dyadic amplitudes, and choosing $\eta,\d$ sufficiently
small in terms of $\e$, proves the theorem.
\end{proof}

Now we turn to proving Proposition~\ref{lem:highhigh}.

\begin{proof}[Proof of Proposition~\ref{lem:highhigh}]
Let $Y$ be the projection of $\{G\ge\lambda\}$ onto the
$x_3$ coordinate. Since $G-D_k\ge(2/5)G$ on $\{G\ge\lambda\}$,
\begin{align*}
  \int_{\{G\ge\lambda\}}G^2
  &\lesssim\int_Y\int_\T|G-D_k|^2\,dx_1dx_3\\
  &=\int_Y S(x_3)\,dx_3,
\end{align*}
where $S(x_3):=\int_\T|G-D_k|^2\,dx_1$ is the horizontal
slice energy. We will bound this integral by separating $S$ into
its diagonal and off-diagonal terms.

First, express $G-D_k$ using its horizontal frequencies. Write
\[
  \Phi_h(n)=(n+h)^3-n^3
\]
and define
\[
  a_{h,n}
  =
  b_{n+h}\overline{b_n}
  \sum_{I\in\mathcal I_k}
  \sum_{\substack{I_\ell\subset I\\n,n+h\in I_\ell}}
      \widehat W_{I,\ell}\bigl(h,\Phi_h(n)\bigr).
\]
The inner sum is over the $r_\ell$-blocks defining $g_{I,\ell}$.
Each weight is nonnegative and has integral one, so its Fourier
multipliers have modulus at most one. Bounded overlap of the
parents therefore gives
\[
  |a_{h,n}|\le6|b_{n+h}b_n|.
\]
Since $G-D_k$ is real-valued,
\[
  (G-D_k)(x_1,x_3)
  =
  2\operatorname{Re}
  \sum_{1\le h<r_\ell}\sum_n
      a_{h,n}e\bigl(hx_1+x_3\Phi_h(n)\bigr).
\]

Parseval in $x_1$ gives
\[
  S(x_3)
  =
  2\sum_{1\le h<r_\ell}
      \left|\sum_n a_{h,n}e(x_3\Phi_h(n))\right|^2.
\]
By Cauchy--Schwarz in the horizontal Fourier series,
\[
  |(G-D_k)(x_1,x_3)|^2\le2r_\ell S(x_3).
\]
For each $x_3\in Y$, there is an $x_1$ with $G(x_1,x_3)\ge\lambda$,
and hence $G-D_k\ge(2/5)\lambda$. Therefore
\begin{equation}\label{eq:slice-energy-lower}
  S(x_3)\gtrsim\frac{\lambda^2}{r_\ell}
  \qquad(x_3\in Y).
\end{equation}

The diagonal of $S$ is
\[
  \Delta
  :=
  \int_\T S(x_3)\,dx_3
  =
  2\sum_{1\le h<r_\ell}\sum_n|a_{h,n}|^2.
\]
Indeed, $\Phi_h$ is strictly increasing on the occupied range
when $h>0$. Cauchy--Schwarz gives
\[
  \sum_n|a_{h,n}|^2
  \lesssim
  \sum_n|b_{n+h}|^2|b_n|^2
  \le\|b\|_4^4,
\]
and hence
\[
  \Delta\lesssim r_\ell\|b\|_4^4.
\]
Together with \eqref{eq:slice-energy-lower}, the hypothesis
$\lambda\ge C_0r_\ell\|b\|_4^2$ ensures that
$S\ge2\Delta$ on $Y$, provided that $C_0$ is sufficiently large.
Writing $\widetilde S=S-\Delta$, we conclude that
\begin{equation}\label{off2}
  S\le2\widetilde S
  \qquad\text{on }Y.
\end{equation}

We next bound the centered slice energy. Expanding gives
\[
  \widetilde S(x_3)
  =
  2\sum_{1\le h<r_\ell}\sum_{n\ne m}
      a_{h,n}\overline{a_{h,m}}\,
      e\bigl(x_3(\Phi_h(n)-\Phi_h(m))\bigr).
\]
The frequencies factor as
\[
  \Phi_h(n)-\Phi_h(m)
  =3h(n-m)(n+m+h).
\]
All three factors are nonzero. Grouping equal frequencies and
applying Plancherel gives
\[
  \int_\T|\widetilde S(x_3)|^2\,dx_3
  =4\sum_{\nu\ne0}
    \left|
      \sum_{\substack{1\le h<r_\ell,\ n\ne m\\
                      3h(n-m)(n+m+h)=\nu}}
        a_{h,n}\overline{a_{h,m}}
    \right|^2.
\]
By the divisor bound, each nonzero frequency has
$O_\eta(N^\eta)$ representations: its factors determine
$h$, $n-m$, and $n+m+h$, and hence determine $n,m$.
Cauchy--Schwarz for each $\nu$ therefore gives
\begin{align}
  \int_\T|\widetilde S(x_3)|^2\,dx_3
  &\lesssim_\eta
    N^\eta\sum_{1\le h<r_\ell}
      \left(\sum_n|a_{h,n}|^2\right)^2
      \notag\\
  &\lesssim_\eta N^\eta r_\ell\|b\|_4^8.
      \label{eq:centered-slice-energy}
\end{align}

Returning to the integral above, \eqref{eq:slice-energy-lower},
\eqref{off2}, and \eqref{eq:centered-slice-energy} give
\begin{align*}
  \int_Y S(x_3)\,dx_3
  &\lesssim
    \frac{r_\ell}{\lambda^2}\int_Y S(x_3)^2\,dx_3\\
  &\lesssim
    \frac{r_\ell}{\lambda^2}
       \int_\T|\widetilde S(x_3)|^2\,dx_3\\
  &\lesssim_\eta
    N^\eta\frac{r_\ell^2\|b\|_4^8}{\lambda^2},
\end{align*}
which proves \eqref{can}.
\end{proof}

\section{The Wooley lift of the stopped fourth moment}\label{sec:lift}

Keep $k,\ell$ fixed and put $r=r_\ell$. We prove
\begin{proposition}\label{lem:highgen}\begin{equation}\label{eq:lift-target}
 \int_{\T^2}|G-D_k|^4\lesssim_\sigma N^{2+\sigma}r^{5/2}.
\end{equation}
\end{proposition}
We first remove the coefficients and averaging weights
by expanding the fourth moment and using orthogonality.
We next establish the major-arc fourth-moment estimate.
On the minor arcs, we follow Wooley's translation and averaging
argument~\cite[proof of Theorem~2.1]{Odd}, introducing the missing
quadratic coordinate.
The lifted frequencies lie near a cone, where decoupling
gives a sixth-moment estimate. Combining the resulting
minor-arc bound with the $L^2$ estimate gives the required
fourth moment.

\subsection{Removing the coefficients and averaging weights}
Recall that the height bound in \eqref{eq:tilt-height} gives
\begin{equation}\label{eq:globalize}
 \int_{\{G\ge\lambda\}}G^2\lesssim \lambda^{-2}
                        \int_{\T^2}|G-D_k|^4.
\end{equation}
Recall the coefficients $a_{d,n}$ and phases
$\Phi_d(n)=(n+d)^3-n^3$ from the proof of
Proposition~\ref{lem:highhigh}. Since $\|b\|_\infty=1$,
we have $|a_{d,n}|\le6$.
Since $G-D_k$ is real-valued, its negative horizontal
frequencies are the complex conjugates of its positive
horizontal frequencies. Thus
\[
 G-D_k=2\operatorname{Re}
   \sum_{1\le d<r}\sum_{N\le n<2N}
       a_{d,n}e(dx_1+t\Phi_d(n)).
\]
Define the unweighted sum
\[
 P_r(x_1,t)=\sum_{1\le d<r}\sum_{n\in [N,2N)}e(dx_1+t\Phi_d(n)).
\]
We claim that $P_r$ majorizes the fourth moment of $G-D_k$:
\begin{equation}\label{eq:majorize}
 \int_{\T^2}|G-D_k|^4\le16\cdot6^4\int_{\T^2}|P_r|^4.
\end{equation}
Since $|2\operatorname{Re}z|^4\le16|z|^4$, it suffices to
expand the fourth moment of the weighted sum and use orthogonality:
\begin{align*}
 \int_{\T^2}\left|
   \sum_{1\le d<r}\sum_{N\le n<2N}
     a_{d,n}e(dx_1+t\Phi_d(n))\right|^4
 &=\sum_{\substack{
     d_1+d_2=d_3+d_4\\
     \Phi_{d_1}(n_1)+\Phi_{d_2}(n_2)
      =\Phi_{d_3}(n_3)+\Phi_{d_4}(n_4)}}
   a_{d_1,n_1}a_{d_2,n_2}
   \overline{a_{d_3,n_3}a_{d_4,n_4}}\\
 &\le6^4\sum_{\substack{
     d_1+d_2=d_3+d_4\\
     \Phi_{d_1}(n_1)+\Phi_{d_2}(n_2)
      =\Phi_{d_3}(n_3)+\Phi_{d_4}(n_4)}}1
  =6^4\int_{\T^2}|P_r|^4.
\end{align*}
Here all sums run over $1\le d_i<r$ and $N\le n_i<2N$,
with $a_{d,n}=0$ for pairs excluded from the original sum.
The comparison sum includes all pairs in these ranges,
removing the requirement that the two endpoints belong
to a common block and permitting $n+d\ge2N$ at the right endpoint.
In particular there is no factor counting parent intervals.
The major--minor dissection below applies to $P_r$ after
this full-torus comparison.

Let $P_r^{(\rho)}$ denote the band of $P_r$ with $\rho\le d<2\rho$, for
$\rho=1,2,4,\ldots,r/2$ running through powers of two. Take
$Q_*=1000Nr$ and set
\[
 \mathfrak M_r=\bigcup_{1\le q\le N}\ \bigcup_{\substack{0\le a<q\\(a,q)=1}}
 \{t:\|t-a/q\|_\T\le(qQ_*)^{-1}\},\qquad
 \mathfrak m_r=\T\setminus\mathfrak M_r.
\]
By Dirichlet approximation, each $t\in\mathfrak m_r$ has a reduced
representation $t=a/q+\beta\pmod1$ with $N<q\le Q_*$ and
$|\beta|\le(qQ_*)^{-1}$.

\subsection{The major-arc estimate}
Write
\[
 P_r(x_1,t)=\sum_{1\le d<r}e(dx_1)S_d(t),
 \qquad
 P_r^{(\rho)}(x_1,t)=\sum_{\rho\le d<2\rho}e(dx_1)S_d(t),
\]
where
\[
 S_d(t)=\sum_{N\le n<2N}e(t\Phi_d(n)).
\]
The major-arc estimate follows from a standard bound for these
quadratic sums. We first state the bound in the form needed here,
and then sum over the horizontal frequencies.

\begin{lemma}[A standard quadratic-sum bound]\label{lem:major-quad}
If $(a,q)=1$, $1\le q\le N$, and $|\beta|\le(qQ_*)^{-1}$,
then, for $1\le d<r$ and $g_d=(3d,q)$,
\begin{equation}\label{eq:major-quad}
 |S_d(a/q+\beta)|\lesssim
 \sqrt{g_d/q}\,\frac{N}{(1+N^2d|\beta|)^{1/2}}
       +\sqrt{q/g_d}\log(2N).
\end{equation}
\end{lemma}

This is a standard consequence of finite Fourier completion,
the quadratic Gauss-sum bound, and the first- and second-derivative
estimates \cite[Theorems~2.1 and~2.2]{GrahamKolesnik1991}.
We include a proof in Appendix~\ref{app:quadratic-sum}
to record the dependence on $d$, $q$, and $\beta$.

\begin{proposition}[Major-arc fourth moment]\label{prop:lift-major-four}
We have
\begin{equation}\label{eq:lift-major-four}
 \int_{\T\times\mathfrak M_r}|P_r|^4
 \lesssim_\sigma N^{2+\sigma}r^2.
\end{equation}
\end{proposition}

\begin{proof}
Fix a dyadic band $\rho\le d<2\rho$ and a major arc
$t=a/q+\beta$. We apply Lemma~\ref{lem:major-quad} to each $S_d$.
Since $(3d,q)\le3(d,q)$ and
$\sum_{d<2\rho}(d,q)\le2\rho\tau(q)$, Parseval and Cauchy--Schwarz in
$x_1$ give
\begin{align*}
 \int_\T |P_r^{(\rho)}(x_1,t)|^4\,dx_1
 &\le \rho\Big(\sum_{\rho\le d<2\rho}|S_d(t)|^2\Big)^2\\
 &\lesssim \frac{N^4\rho^3\tau(q)^2}{q^2(1+N^2\rho|\beta|)^2}
                  +\rho^3q^2\log^4(2N).
\end{align*}
There are at most $q$ numerators for each denominator $q$.
Integrating the first term over $\beta\in\R$ and using the
standard divisor bound gives
\begin{align*}
 &\sum_{q\le N}q\,\frac{N^4\rho^3\tau(q)^2}{q^2}
       \int_\R(1+N^2\rho|\beta|)^{-2}\,d\beta\\
 &\qquad\lesssim N^2\rho^2\sum_{q\le N}\frac{\tau(q)^2}{q}
       \lesssim_\sigma N^{2+\sigma}\rho^2.
\end{align*}
For the second term, we use the actual arc width $2/(qQ_*)$:
\begin{align*}
 \sum_{q\le N}q\,\frac{2}{qQ_*}\rho^3q^2\log^4(2N)
 &\lesssim N^2\frac{\rho^3}{r}\log^4(2N)\\
 &\lesssim_\sigma N^{2+\sigma}\rho^2,
\end{align*}
where we used $Q_*=1000Nr$ and $\rho\le r$.
Thus
\[
 \int_{\T\times\mathfrak M_r}|P_r^{(\rho)}|^4
 \lesssim_\sigma N^{2+\sigma}\rho^2.
\]
Summing the fourth-root norms over the dyadic bands, and using
$\sum_{\rho<r}\rho^{1/2}\lesssim r^{1/2}$, proves the proposition.
\end{proof}

\subsection{The minor-arc mean value estimate}
On the minor arcs, our goal is the following sixth-moment estimate.

\begin{proposition}[Minor-arc sixth moment]\label{prop:lift-minor-six}
We have
\begin{equation}\label{eq:minor-six}
 \int_{\T\times\mathfrak m_r}|P_r|^6
 \lesssim_\sigma N^{3+\sigma}r^4.
\end{equation}
\end{proposition}

We first write $P_r=\sum_{\rho<r}P_r^{(\rho)}$, where $\rho$ runs
over powers of two. For each piece, we will prove
\[
 \int_{\T\times\mathfrak m_r}|P_r^{(\rho)}|^6
 \lesssim_\sigma N^{3+\sigma}r\rho^3.
\]
The proposition then follows by summing the sixth-root norms,
using $\sum_{\rho<r}\rho^{1/2}\lesssim r^{1/2}$.

Fix a dyadic band $1\le\rho<r$.
We follow Wooley's translation and averaging argument
\cite[proof of Theorem~2.1]{Wooley2012Waring}, with the correction
in \cite{Wooley2015WaringCorrigendum}, as used in
\cite[Theorem~2.1]{Odd}. We retain his notation $y$ for the
translation and $K(\gamma)$ for the completion kernel.

Our next step is to express $P_r^{(\rho)}$ in terms of a
three-dimensional sum, restricted to the plane $x_2=0$:
\[
 P_r^{(\rho)}(x_1,t)
 =\int_\T\mathfrak f_{\rho,y}(x_1,0,t;\gamma)
       K(\gamma)\,d\gamma.
\]
We want this representation for every integer $1\le y\le N$.
After the translation $n=v-y$, the $\gamma$ integral will impose
the original condition $N\le v-y<2N$, while allowing the sum in
$v$ to run over the fixed interval $[N,3N)$.
To obtain this representation, write $\Gamma(v)=(v,v^2,v^3)$ and define
\[
 \mathfrak f_{\rho,y}(\mathbf x;\gamma)
 =\sum_{\rho\le d<2\rho}\sum_{N\le v<3N}
   e\bigl(\mathbf x\cdot(\Gamma(v+d-y)-\Gamma(v-y))
             +\gamma(v-y)\bigr)
\]
for integers $0\le y\le N$, and put
\[
 K(\gamma)=\sum_{N\le n<2N}e(-\gamma n).
\]
The interval defining $\mathfrak f_{\rho,y}$ and the kernel $K$
are independent of $y$. The following proposition rewrites each
translated sum in terms of the same sum $\mathfrak f_{\rho,0}$,
evaluated at $x_2=-3yt$. Averaging over $y$ will then let us replace
these values by an integral in the missing quadratic coordinate.
The minor-arc condition controls the cost of this averaging,
and cone decoupling estimates the resulting full mean value.

\begin{proposition}[Translation and completion]\label{prop:wooley-completion}
For each integer $1\le y\le N$, we have
\begin{align}
 P_r^{(\rho)}(x_1,t)
 &=\int_\T \mathfrak f_{\rho,y}(x_1,0,t;\gamma)
                    K(\gamma)\,d\gamma\notag\\
 &=\int_\T e(-y\gamma)
       \mathfrak f_{\rho,0}(x_1+3y^2t,-3yt,t;\gamma)
                    K(\gamma)\,d\gamma.
 \label{eq:wooley-identity}
\end{align}
Moreover, $\|K\|_{L^1(\T)}\lesssim\log(2N)$.
\end{proposition}

\begin{proof}
The first identity follows from orthogonality:
\[
 \int_\T e(\gamma(v-y))K(\gamma)\,d\gamma
 =\one_{[N,2N)}(v-y).
\]
Since $[N,2N)+y\subset[N,3N)$, this recovers the original
summation interval after the translation $n=v-y$.
For the second identity, the binomial theorem gives
\[
 \Phi_d(v-y)
 =\Phi_d(v)-3y\bigl((v+d)^2-v^2\bigr)+3y^2d.
\]
Consequently,
\[
 \mathfrak f_{\rho,y}(x_1,0,t;\gamma)
 =e(-y\gamma)
   \mathfrak f_{\rho,0}(x_1+3y^2t,-3yt,t;\gamma).
\]
Finally, the geometric-series bound gives
\[
 \|K\|_{L^1(\T)}
 \lesssim\int_\T\min\{N,\|\gamma\|_\T^{-1}\}\,d\gamma
 \lesssim\log(2N).
\]
\end{proof}

\subsection{Averaging on the minor arcs}
We now use \eqref{eq:wooley-identity} to estimate the sixth moment
of $P_r^{(\rho)}$. By H\"older's inequality, for every $1\le y\le N$,
\[
 |P_r^{(\rho)}(x_1,t)|^6
 \le\|K\|_1^5\int_\T |K(\gamma)|
    |\mathfrak f_{\rho,0}(x_1+3y^2t,-3yt,t;\gamma)|^6\,d\gamma.
\]
Integrating in $x_1$ removes the translation $3y^2t$.
The left-hand side is independent of $y$, so we may average
the right-hand side over $1\le y\le N$. We are therefore led to
the values of $\mathfrak f_{\rho,0}$ at the points $x_2=-3yt$.

To replace these sampled values by an integral in $x_2$, recall
that the quadratic frequencies of $\mathfrak f_{\rho,0}$ are
$d(2v+d)=O(N\rho)$. Thus $|\mathfrak f_{\rho,0}|^6$ has
$x_2$ frequencies of size at most $100N\rho$.
Take the finite Fourier kernel
\[
 \mathcal D_\rho(u)=\sum_{|m|\le100N\rho}e(mu).
\]
Fourier inversion gives
\[
 |\mathfrak f_{\rho,0}(x_1,-3yt,t;\gamma)|^6
 =\int_\T |\mathfrak f_{\rho,0}(x_1,x_2,t;\gamma)|^6
       \mathcal D_\rho(-3yt-x_2)\,dx_2.
\]
The geometric-series bound gives
$|\mathcal D_\rho(u)|\lesssim\min\{N\rho,\|u\|_\T^{-1}\}$.
Taking absolute values, we obtain
\[
 |\mathfrak f_{\rho,0}(x_1,-3yt,t;\gamma)|^6
 \lesssim\int_\T |\mathfrak f_{\rho,0}(x_1,x_2,t;\gamma)|^6
       \min\{N\rho,\|x_2+3yt\|_\T^{-1}\}\,dx_2.
\]
The kernel is centered at the sampled point $-3yt$.
Averaging these kernels over $y$ gives
\[
 \Psi_\rho(t,x_2)
 =\frac1N\sum_{y=1}^N
       \min\{N\rho,\|3yt+x_2\|_\T^{-1}\}.
\]
Combining the preceding inequalities and integrating over
$t\in\mathfrak m_r$, we obtain
\begin{equation}\label{eq:wooley-kernel}
 \int_{\T\times\mathfrak m_r}|P_r^{(\rho)}|^6
 \lesssim\|K\|_1^5\int_\T |K(\gamma)|
   \int_{\T^2\times\mathfrak m_r}
       |\mathfrak f_{\rho,0}(\mathbf x;\gamma)|^6
       \Psi_\rho(t,x_2)\,d\mathbf x\,d\gamma.
\end{equation}
We have introduced the missing quadratic coordinate at the cost
of the weight $\Psi_\rho$. It remains to bound this weight
uniformly on the minor arcs.

\begin{proposition}[The minor-arc kernel]\label{prop:wooley-kernel}
We have
\begin{equation}\label{eq:packing}
 \sup_{t\in\mathfrak m_r}\|\Psi_\rho(t,\cdot)\|_\infty
 \lesssim r\log(2N).
\end{equation}
\end{proposition}

\begin{proof}
Write $t=a/q+\beta\pmod1$ with
$N<q\le Q_*$ and $|\beta|\le(qQ_*)^{-1}$, and set
$q_0=q/(3,q)>N/3$.
Partition $1,\ldots,N$ into at most three consecutive groups
of length at most $q_0$. In each group the points $3ya/q$
are distinct and $1/q_0$-separated. The points $3yt$ remain
separated by at least
\[
 \frac1{q_0}-3N|\beta|\ge\frac1{2q_0}.
\]
There are at most a constant number of points in each
distance interval of width $1/(2q_0)$ about $-x_2$.
For each group, we therefore have
\begin{align*}
 \sum_{y\text{ in the group}}
     \min\{N\rho,\|3yt+x_2\|_\T^{-1}\}
 &\lesssim N\rho+
       \sum_{\nu=1}^{q_0}\min\{N\rho,q_0/\nu\}\\
 &\lesssim N\rho+q_0\log(2q_0).
\end{align*}
Summing over the groups and dividing by $N$ gives
\[
 \Psi_\rho(t,x_2)
 \lesssim \rho+\frac qN\log(2q)
 \lesssim r\log(2N),
\]
since $q\le Q_*=1000Nr$ and $r\le N$.
\end{proof}

\begin{proposition}[Minor-arc averaging]\label{prop:wooley-averaging}
For each dyadic $1\le\rho<r$, we have
\begin{equation}\label{eq:wooley-lift}
 \int_{\T\times\mathfrak m_r}|P_r^{(\rho)}|^6
 \lesssim r\bigl(\log(2N)\bigr)^7
   \sup_{\gamma\in\T}\int_{\T^3}
        |\mathfrak f_{\rho,0}(\mathbf x;\gamma)|^6\,d\mathbf x.
\end{equation}
\end{proposition}

\begin{proof}
Apply Proposition~\ref{prop:wooley-kernel} to \eqref{eq:wooley-kernel},
extend the inner integral to $\T^3$, and use
$\|K\|_1\lesssim\log(2N)$.
The six completion factors and the averaging kernel give
\[
 \int_{\T\times\mathfrak m_r}|P_r^{(\rho)}|^6
 \lesssim r\log(2N)\,\|K\|_1^6
     \sup_{\gamma\in\T}\int_{\T^3}|\mathfrak f_{\rho,0}|^6,
\]
which proves \eqref{eq:wooley-lift}.
\end{proof}

\subsection{The cone estimate for the lifted polynomial}
The remaining full mean value is bounded by cone decoupling.
Within each sector, both endpoints lie in an interval of length
$O(\rho)$, so the cubic mean value theorem bounds the contribution.

\begin{proposition}[The lifted sixth moment]\label{prop:lift-cone-six}
Uniformly for $\gamma\in\T$, we have
\begin{equation}\label{eq:cone-six}
 \int_{\T^3}|\mathfrak f_{\rho,0}(\mathbf x;\gamma)|^6\,d\mathbf x
 \lesssim_\sigma N^{3+\sigma}\rho^3.
\end{equation}
\end{proposition}

\begin{proof}
Fix $\gamma\in\T$ and suppress it from the notation.
Set $z=v+d/2$. After dividing the frequency coordinates by
$(\rho,N\rho,N^2\rho)$, we have
\[
 \left(\frac d\rho,\frac{2dz}{N\rho},
       \frac{3dz^2+d^3/4}{N^2\rho}\right)
 =\frac d\rho\left(1,\frac{2z}{N},\frac{3z^2}{N^2}\right)
   +\left(0,0,\frac{d^3}{4N^2\rho}\right).
\]
The first term on the right lies on the cone $4\xi_1\xi_3=3\xi_2^2$,
and the last term is $O((\rho/N)^2)$.

Partition the $z$-range into intervals $J_\theta$ of length $\rho$,
and let $\mathfrak f_{\rho,0,\theta}$ be the sum over
$v+d/2\in J_\theta$. These give $O(N/\rho)$ cone sectors of aperture
$\rho/N$. Cone decoupling \cite[Theorem~1.2]{BD} gives\footnote{For the
torus inequality, put
$\widetilde{\mathfrak f}(\mathbf x)
=\mathfrak f_{\rho,0}(x_1/\rho,x_2/(N\rho),x_3/(N^2\rho))$.
Apply Euclidean decoupling after multiplying by $\chi(\mathbf x/L)$,
where $\chi\ne0$ is Schwartz with compact Fourier support. Fixed
enlargements of the sectors accommodate this cutoff for large $L$.
Divide the sixth powers by $L^3\|\chi\|_6^6$ and use periodicity:
\[
 \lim_{L\to\infty}
 \frac{\int_{\R^3}|\chi(\mathbf x/L)
           \widetilde{\mathfrak f}(\mathbf x)|^6\,d\mathbf x}
      {L^3\|\chi\|_6^6}
 =\int_{\T^3}|\mathfrak f_{\rho,0}|^6.
\]
The same limit holds for each sector piece.}
\[
 \|\mathfrak f_{\rho,0}\|_6^6
 \lesssim_\varepsilon N^\varepsilon
       \Big(\sum_\theta\|\mathfrak f_{\rho,0,\theta}\|_6^2\Big)^3.
\]
When $\rho\asymp N$, the same inequality follows directly from
the triangle inequality, since there are only $O(1)$ pieces.

Fix one sector. Since $v=z-d/2$ and $v+d=z+d/2$,
\[
 z\in[a,a+\rho),\quad \rho\le d<2\rho
 \quad\Longrightarrow\quad v,v+d\in[a-\rho,a+2\rho].
\]
Expanding its sixth moment, orthogonality imposes
\[
 \sum_{i=1}^3(v_i+d_i)^j+\sum_{i=4}^6v_i^j
 =\sum_{i=4}^6(v_i+d_i)^j+\sum_{i=1}^3v_i^j,
 \qquad j=1,2,3.
\]
All twelve endpoints lie in the same interval of length $3\rho$.
Since $|e(\gamma v)|=1$, taking absolute values and dropping
the restrictions on the pairs gives
\[
  \int_{\T^3}|\mathfrak f_{\rho,0,\theta}|^6
  \lesssim J_{6,3}(C\rho)
  \lesssim_\varepsilon \rho^{6+\varepsilon}.
\]
Here $J_{6,3}(m)$ counts two sextuples in $[1,m]$ whose power
sums of orders $1,2,3$ agree; a common integer translation
preserves these equations. The last bound is Wooley's cubic
mean value theorem \cite[Theorem~1.1]{VMVT}.
Substituting into the decoupling inequality, we obtain
\begin{align*}
 \|\mathfrak f_{\rho,0}\|_6^6
 &\lesssim_\varepsilon
 N^\varepsilon\left(\frac N\rho\,\rho^{2+\varepsilon/3}\right)^3\\
 &=N^{3+\varepsilon}\rho^{3+\varepsilon}
 \le N^{3+2\varepsilon}\rho^3.
\end{align*}
Taking $\varepsilon=\sigma/2$ proves \eqref{eq:cone-six},
uniformly in $\gamma$.
\end{proof}

\begin{proof}[Proof of Proposition~\ref{prop:lift-minor-six}]
Combining Propositions~\ref{prop:wooley-averaging} and
\ref{prop:lift-cone-six}, and absorbing the logarithms into $N^\sigma$, gives
\[
 \int_{\T\times\mathfrak m_r}|P_r^{(\rho)}|^6
 \lesssim_\sigma N^{3+\sigma}r\rho^3.
\]
Minkowski's inequality and the geometric sum of the sixth roots give
\[
 \|P_r\|_{L^6(\T\times\mathfrak m_r)}
 \lesssim_\sigma N^{1/2+\sigma/6}r^{1/6}
       \sum_{\rho<r}\rho^{1/2}
 \lesssim_\sigma N^{1/2+\sigma/6}r^{2/3},
\]
where the sum runs over powers of two. Raising this to the sixth power
proves \eqref{eq:minor-six}.
\end{proof}

\begin{proof}[Proof of Proposition~\ref{lem:highgen}]
Proposition~\ref{prop:lift-major-four} gives the major-arc bound
$N^{2+\sigma}r^2$. For the minor arcs,
$\|P_r\|_2^2=N(r-1)$ because the horizontal frequency determines
$d$, and $\Phi_d$ is strictly increasing on $[N,2N)$.
Thus Proposition~\ref{prop:lift-minor-six} gives
\begin{align*}
 \int_{\T\times\mathfrak m_r}|P_r|^4
 &\le\Big(\int_{\T^2}|P_r|^2\Big)^{1/2}
       \Big(\int_{\T\times\mathfrak m_r}|P_r|^6\Big)^{1/2}\\
 &\lesssim_\sigma (Nr)^{1/2}(N^{3+\sigma}r^4)^{1/2}
  \le N^{2+\sigma}r^{5/2}.
\end{align*}
Together with \eqref{eq:majorize}, this proves \eqref{eq:lift-target}.
\end{proof}

Thus the factor $r^{1/2}$ is lost in the minor-arc estimate.
In the next subsection, the stopping-scale bound converts this
loss into one additional power of the amplitude.

\subsection{Summing the stopping scales for the ninth moment}\label{sec:ninth-moment-summation}
Assume without loss of generality that $\|b\|_\infty=1$. For $\alpha\ge C\|b\|_2$, every point in
$\mathcal U_\alpha$ has both a broad parent and a first crossing.
Fix $k$, and take $r=r_\ell$ with a nonempty selected set.
The preceding failed test in Lemma~\ref{lem:crossing-control} and
the bound on consecutive scale ratios give
\[
 r\lesssim \frac{r_\ell}{r_{\ell-1}}
             \frac{\|b\|_2^2r_k}{\alpha^2}
   \lesssim N^\delta\frac{\|b\|_2^2r_k}{\alpha^2}.
\]
The height in \eqref{eq:tilt-height} gives
$\lambda\gtrsim\alpha^2r/r_k$. Combining
\eqref{eq:tilt-height}, \eqref{eq:globalize} and \eqref{eq:lift-target},
\begin{align*}
 \alpha^8\sum_I |U_\alpha^k(I,\ell)|
 &\lesssim_{\delta,\sigma}
   N^{2+8\delta+\sigma}\frac{\alpha^4r^{5/2}}{\lambda^2}\\
 &\lesssim_{\delta,\sigma}
   N^{2+8\delta+\sigma}r_k^2r^{1/2}\\
 &\lesssim_{\delta,\sigma}
   N^{2+(17/2)\delta+\sigma}
   r_k^{5/2}\frac{\|b\|_2}{\alpha}.
\end{align*}
Thus the square root of the stopping scale can be exchanged for
one additional power of the amplitude. Multiply by $\alpha$ and
sum over the $O_\delta(1)$ choices of $\ell$ for each $k$, then use
$\sum_k r_k^{5/2}\lesssim N^{5/2}$. We obtain
\[
 \alpha^9|\mathcal U_\alpha|
 \lesssim_{\delta,\sigma}
 N^{9/2+(17/2)\delta+\sigma}\|b\|_2.
\]
Below $C\|b\|_2$, Parseval bounds the ninth moment by
\[
 (C\|b\|_2)^7\sum_n|b_n|^2
 \lesssim\|b\|_2^9\le N^4\|b\|_2,
\]
where we used $\|b\|_\infty=1$.
Above this height, $|F[b]|\le N$ leaves $O(\log(2N))$ dyadic
amplitude bands. Choose $\delta,\sigma>0$ so that
$(17/2)\delta+\sigma<\eps$, absorb the logarithm, and restore
homogeneity to obtain \eqref{eq:finalnine}.

\appendix
\section{The quadratic-sum bound}\label{app:quadratic-sum}

\begin{proof}[Proof of Lemma~\ref{lem:major-quad}]
Put $m=q/g_d$ and $a'=3ad/g_d$, so that $(a',m)=1$.
The rational quadratic factor has period $m$. Its finite Fourier
expansion gives
\[
 S_d(a/q+\beta)
 =e(ad^3/q)\sum_{j=0}^{m-1}c_j
   \sum_{N\le n<2N}e\left(\beta\Phi_d(n)+\frac{jn}{m}\right),
\]
where
\[
 c_j=\frac1m\sum_{u\bmod m}
       e\left(\frac{a'u^2+(a'd-j)u}{m}\right).
\]
The standard quadratic Gauss-sum bound gives $|c_j|\le\sqrt{2/m}$.
For completeness, squaring the sum gives
\[
 |mc_j|^2
 =\sum_{h\bmod m}e\left(\frac{a'h^2+(a'd-j)h}{m}\right)
    \sum_{u\bmod m}e\left(\frac{2a'hu}{m}\right)
 \le2m,
\]
since the inner sum vanishes unless $m\mid2h$, which leaves
at most two choices of $h$.

We first estimate the term $j=0$. If $\beta\ne0$, then
$|(\beta\Phi_d)''|=6d|\beta|$, so the second-derivative test
\cite[Theorem~2.2]{GrahamKolesnik1991} gives
\[
 \left|\sum_{N\le n<2N}e(\beta\Phi_d(n))\right|
 \lesssim N(d|\beta|)^{1/2}+(d|\beta|)^{-1/2}.
\]
Here $Nd|\beta|\le d/(1000qr)<1$, so the first term is
absorbed by the second. Combining with the trivial bound $N$ gives
\[
 \left|\sum_{N\le n<2N}e(\beta\Phi_d(n))\right|
 \lesssim \min\{N,(d|\beta|)^{-1/2}\}
 \lesssim \frac{N}{(1+N^2d|\beta|)^{1/2}}.
\]
At $\beta=0$ the same final bound follows directly.
Multiplying by $|c_0|\le\sqrt{2/m}$ gives the first term
in \eqref{eq:major-quad}.

For $1\le j<m$, put $j_*=\min(j,m-j)$. On $[N,2N]$,
the major-arc width gives
\[
 |\beta\Phi_d'(u)|
 \le15Nd|\beta|
 \le\frac{15}{1000q}
 <\frac1{4m}.
\]
Thus the derivative of $\beta\Phi_d(u)+ju/m$ is monotone
and has distance at least $3j_*/(4m)$ from the nearest integer.
The first-derivative test (the Kusmin--Landau inequality)
\cite[Theorem~2.1]{GrahamKolesnik1991} therefore gives
\[
 \left|\sum_{N\le n<2N}
       e\left(\beta\Phi_d(n)+\frac{jn}{m}\right)\right|
 \lesssim \frac{m}{j_*}.
\]
Summing these terms, we obtain
\[
 \sum_{j=1}^{m-1}|c_j|
   \left|\sum_{N\le n<2N}
       e\left(\beta\Phi_d(n)+\frac{jn}{m}\right)\right|
 \lesssim \sqrt m\log(2m)
 \le\sqrt m\log(2N).
\]
This is the second term in \eqref{eq:major-quad} and completes
the proof.
\end{proof}

\bibliographystyle{alpha}
\bibliography{AnalysisBibliography}

\begin{thebibliography}{FGM23b}

\bibitem[BD15]{BD}
Jean Bourgain and Ciprian Demeter.
\newblock The proof of the {$l^2$} decoupling conjecture.
\newblock {\em Ann. of Math. (2)}, 182(1):351--389, 2015.

\bibitem[Bou93]{front:Bourgain1993}
Jean Bourgain.
\newblock Fourier transform restriction phenomena for certain lattice subsets
  and applications to nonlinear evolution equations. {II}. {The KdV}-equation.
\newblock {\em Geometric and Functional Analysis}, 3(3):209--262, 1993.

\bibitem[FGM23a]{FGMDirichlet}
Yuqiu Fu, Larry Guth, and Dominique Maldague.
\newblock Decoupling inequalities for short generalized {Dirichlet} sequences.
\newblock {\em Analysis \& PDE}, 16(10):2401--2464, 2023.

\bibitem[FGM23b]{front:FGM2023}
Yuqiu Fu, Larry Guth, and Dominique Maldague.
\newblock Sharp superlevel set estimates for small cap decouplings of the
  parabola.
\newblock {\em Rev. Mat. Iberoam.}, 39(3):975--1004, 2023.

\bibitem[GK91]{GrahamKolesnik1991}
S.~W. Graham and G.~Kolesnik.
\newblock {\em Van der {Corput}'s Method of Exponential Sums}, volume 126 of
  {\em London Mathematical Society Lecture Note Series}.
\newblock Cambridge University Press, Cambridge, 1991.

\bibitem[GM22]{front:GM2022}
Larry Guth and Dominique Maldague.
\newblock Amplitude dependent wave envelope estimates for the cone in
  {$\mathbb{R}^3$}.
\newblock arXiv:2206.01093, 2022.

\bibitem[HL13]{front:HuLi2013}
Yi~Hu and Xiaochun Li.
\newblock Discrete {Fourier} restriction associated with {KdV} equations.
\newblock {\em Analysis \& PDE}, 6(4):859--892, 2013.

\bibitem[HW22]{front:HughesWooley2022}
Kevin Hughes and Trevor~D. Wooley.
\newblock Discrete restriction for {$(x,x^3)$} and related topics.
\newblock {\em International Mathematics Research Notices},
  2022(20):15612--15631, 2022.

\bibitem[LD18]{front:LaiDing2018}
Xudong Lai and Yong Ding.
\newblock A note on the discrete {Fourier} restriction problem.
\newblock {\em Proceedings of the American Mathematical Society},
  146(9):3839--3846, 2018.

\bibitem[LW26]{front:LaiWu2026}
Xudong Lai and Hongxu Wu.
\newblock An improved estimate for discrete {$L^8$} restriction on the cubic
  curve.
\newblock arXiv:2611.32210, 2026.

\bibitem[Wan26]{front:Wang2026}
Xiangyu Wang.
\newblock Small cap decoupling, exponential sums and lattice points.
\newblock arXiv:2611.41762, 2026.

\bibitem[Woo12]{Wooley2012Waring}
Trevor~D. Wooley.
\newblock The asymptotic formula in {Waring}'s problem.
\newblock {\em International Mathematics Research Notices}, 2012(7):1485--1504,
  2012.

\bibitem[Woo15a]{Wooley2015WaringCorrigendum}
Trevor~D. Wooley.
\newblock Corrigendum: The asymptotic formula in {Waring}'s problem, {Internat.
  Math. Res. Notices} (2012), no. 7, 1485--1504.
\newblock {\em International Mathematics Research Notices}, 2015(20):10702,
  2015.

\bibitem[Woo15b]{front:Wooley2015}
Trevor~D. Wooley.
\newblock Mean value estimates for odd cubic {Weyl} sums.
\newblock {\em Bulletin of the London Mathematical Society}, 47(6):946--957,
  2015.

\bibitem[Woo15c]{Odd}
Trevor~D. Wooley.
\newblock Mean value estimates for odd cubic {Weyl} sums.
\newblock {\em Bulletin of the London Mathematical Society}, 47(6):946--957,
  2015.

\bibitem[Woo16]{VMVT}
Trevor~D. Wooley.
\newblock The cubic case of the main conjecture in {Vinogradov}'s mean value
  theorem.
\newblock {\em Adv. Math.}, 294:532--561, 2016.

\end{thebibliography}
%***************************************

\end{document}